\documentclass[reqno]{amsart}

\usepackage[absolute,overlay]{textpos}
\usepackage{eso-pic}
\usepackage[a4paper,margin=1.21in]{geometry}
\usepackage{mathrsfs}
\usepackage{amsfonts,  amsmath}
\usepackage{mathtools}

\usepackage{silence}
\ActivateWarningFilters

\usepackage{graphicx}
\usepackage{enumerate,  enumitem}
\usepackage{amsthm, amssymb, amsmath}  
\usepackage[hidelinks]{hyperref}
\usepackage{mathtools}
\usepackage{tikz}
\usepackage{tikz-cd}
\usetikzlibrary{positioning, arrows,automata,arrows.meta}

\newcommand{\pres}[3]{\textnormal{#1} \langle #2 \mid #3 \rangle}

\newcommand{\R}{\mathbb{R}}
\newcommand{\Z}{\mathbb{Z}}

\newcommand{\cQ}{\mathcal{Q}}

\newcommand{\cT}{\mathcal{T}}

\newcommand{\ab}{\mathrm{ab}}

\DeclareMathOperator{\rk}{rk}

\DeclareMathOperator{\Hom}{Hom}

\DeclareMathOperator{\cd}{cd}

\DeclareMathOperator{\BS}{BS}
\DeclareMathOperator{\EH}{EH}
\DeclareMathOperator{\HH}{H}
\DeclareMathOperator{\Stab}{Stab}
\DeclareMathOperator{\Aut}{Aut}
\DeclareMathOperator{\Out}{Out}

\makeatletter
\newsavebox{\@brx}
\newcommand{\llangle}[1][]{\savebox{\@brx}{\(\m@th{#1\langle}\)}%
  \mathopen{\copy\@brx\kern-0.5\wd\@brx\usebox{\@brx}}}
\newcommand{\rrangle}[1][]{\savebox{\@brx}{\(\m@th{#1\rangle}\)}%
\mathclose{\copy\@brx\kern-0.5\wd\@brx\usebox{\@brx}}}
\makeatother

\newtheorem{theorem}{Theorem} 
\newtheorem*{theorem*}{Theorem}
\numberwithin{theorem}{section}
\numberwithin{equation}{section}
\newtheorem{lemma}[theorem]{Lemma}     
\newtheorem{corollary}[theorem]{Corollary}
\newtheorem*{corollary*}{Corollary}
\newtheorem{proposition}[theorem]{Proposition}
\newtheorem*{proposition*}{Proposition}

\newtheorem*{question*}{Question}
\numberwithin{question}{section}
\newtheorem{mainthm}{Theorem}

\theoremstyle{definition}

\newtheorem*{definition*}{Definition}

\numberwithin{example}{section}

\newtheorem*{remark*}{Remark}

\newcommand{\authorentry}[4]{%
  \author{#1}%
  \address{%
    \hspace*{-\parindent}%
    \textnormal{\bfseries #2}\newline
    \textnormal{#3}%
  }%
  \email{#4}%
}

\begin{document}

\title[SQ-universality and bounded cohomology of one-relator groups]{SQ-universality and bounded cohomology of subgroups of one-relator groups}

\authorentry
  {Carl-Fredrik Nyberg-Brodda}
  {Carl-Fredrik Nyberg-Brodda}
  {June E Huh Center for Mathematical Challenges,
   Korea Institute for Advanced Study,
   Seoul 02455, Korea}
  {cfnb@kias.re.kr}

\thanks{The author is supported by KIAS Individual Grant HP094701 at the June E Huh Center for Mathematical Challenges at Korea Institute for Advanced Study (KIAS), and by the Mid-Career Researcher Program (RS-2023-00278510) through the National Research Foundation of the Government of Korea.}

\date{\today}




\begin{abstract} 
We prove that every ascending HNN extension of a finitely generated non-abelian free group virtually surjects onto a non-elementary hyperbolic group. As a consequence, we prove that every finitely generated subgroup of a one-relator group is either amenable or SQ-universal. This resolves a well-known conjecture of P.\ M.\ Neumann from 1969. We also deduce that every non-amenable finitely generated subgroup of a one-relator group has infinite-dimensional second bounded cohomology, answering a question of Grigorchuk from 1996. 
\end{abstract}

\maketitle 

\noindent In a landmark 1949 article, Higman, Neumann \& Neumann \cite{Higman1949} introduced what is today called \textit{HNN extensions}, and proved a number of remarkable consequences of their construction (see \cite{Bridson2026} for a recent survey). One of their chief results is that every countable group can be embedded in a two-generated group. This theorem can obviously be restated as saying that every countable group can be embedded into a quotient of the free group $F_2$ on two generators. Inspired by this, P.\ M.\ Neumann, son of the second and third authors of \cite{Higman1949}, defined a group $G$ to be \textit{SQ-universal} if every countable group embeds into some quotient of $G$, making $F_2$ the first example of an SQ-universal group. In 1969, he formulated the conjecture, published four years later \cite[p. 5]{Neumann1973}, that every one-relator group is either solvable or SQ-universal.

His conjecture has remained open since then. Nevertheless, a number of partial results have appeared; importantly, the conjecture is known to hold for one-relator groups with at least three generators, by a theorem of Baumslag \& Pride \cite{Baumslag1978} (cf.\ also \cite{Sacerdote1974}), but the two-generator case has proved considerably more difficult. Following work by Minasyan \& Osin \cite{Minasyan2015} on acylindrically hyperbolic groups, Button \& Kropholler \cite{Button2016} reduced Neumann's conjecture to the case of strictly ascending HNN extensions of finitely generated free groups. Our first main result concerns precisely this latter class of groups. 

\begin{mainthm}\label{Thm1:virutal-surject}
Let $F$ be a finitely generated non-abelian free group, and let $\varphi \colon F \hookrightarrow F$ be an injective endomorphism. Then the ascending HNN extension $F \ast_\varphi$ virtually surjects a non-elementary hyperbolic group. 
\end{mainthm}

To see the relevance of this theorem to the setting of Neumann's conjecture, recall that a famous theorem of Ol'shanskii \cite{Olshanskii1995} and Delzant \cite{Delzant1996} states that every non-elementary hyperbolic group is SQ-universal. Since SQ-universality is preserved by pre-images of quotient maps and under passage to finite index supergroups, Theorem~\ref{Thm1:virutal-surject} implies that every ascending HNN extension of a finitely generated non-abelian free group is SQ-universal. By combining Theorem~\ref{Thm1:virutal-surject} with a case-by-case analysis of subgroups of one-relator groups, we obtain the following stronger resolution of Neumann's conjecture.

\begin{mainthm}\label{Thm2:one-realtor-SQ}
Let $H$ be a finitely generated subgroup of a one-relator group. Then precisely one of the following holds:
\begin{enumerate}[label=(\roman*)]
\item $H$ is cyclic, infinite dihedral, or isomorphic to $\BS(1,n)$ for some $n \neq 0$.
\item $H$ is SQ-universal.
\end{enumerate}
\end{mainthm}

In particular, since all groups in Theorem~\ref{Thm2:one-realtor-SQ}(i) are amenable, we see that every finitely generated subgroup of a one-relator group is either amenable or SQ-universal. Consequently, we can immediately deduce Neumann's conjecture. 

\begin{corollary*}
Every non-solvable one-relator group is SQ-universal. 
\end{corollary*}

Our original motivation for studying the groups appearing in Theorem~\ref{Thm1:virutal-surject} comes from a somewhat different source, namely that of \textit{bounded cohomology}. In 1996, Grigorchuk \cite{Grigorchuk1996} asked whether the second bounded cohomology $\HH^2_b(G, \R)$ of every non-amenable one-relator group $G$ is non-trivial. As in the case of Neumann's conjecture above, the core difficulty comes from the case of ascending HNN extensions of free groups. Our Theorem~\ref{Thm1:virutal-surject} lets us answer Grigorchuk's question completely, in the following stronger form. 

\begin{mainthm}\label{Thm3:bounded-cohomology-grigorchuk}
Let $H$ be a non-amenable finitely generated subgroup of a one-relator group. Then the kernel of the comparison map $\HH^2_b(H, \R) \to \HH^2(H, \R)$ is infinite-dimensional. 
\end{mainthm}

In particular, we deduce that the second bounded cohomology of a finitely generated subgroup of a one-relator group is either trivial or infinite-dimensional, and the former occurs precisely when the subgroup is amenable. Our Theorem~\ref{Thm3:bounded-cohomology-grigorchuk} also strengthens a recent result of Button \cite[Theorem~7.3]{Button2026}, who studied the same problem in connection with the $p$-adic analyticity of pro-$p$ completions.

The key to our proof of Theorem~\ref{Thm1:virutal-surject} is to consider ascending HNN extensions not only of free groups, but of the somewhat larger class of free products of cyclic groups in which every finite free factor has odd order (we call such groups \textit{odd-plain} groups). Using a theorem of Louder \cite{Louder2013} on adjoining roots, we then construct quotients of the HNN extensions, and the resulting bases have strictly smaller complexity, all while preserving a suitable non-abelian finite image of the base group. By an inductive argument, this yields the desired virtual surjection. 

The article is organized as follows. In \S\ref{Sec:proof-of-theoremvirtualsurject}, we prove Theorem~\ref{Thm1:virutal-surject}, starting with our key technical lemma about quotients of ascending HNN extensions of odd-plain groups (Lemma~\ref{Lem:key-lemma}). In \S\ref{Sec:SQ-universality}, we extend a classification of one-relator groups due to Minasyan \& Valiunas \cite{Minasyan2026} to their finitely generated subgroups (Proposition~\ref{Prop:non-amenable-subgroups-of-OR}), and deduce Theorem~\ref{Thm2:one-realtor-SQ} by a heavy dose of external results about acylindrically hyperbolic groups. Finally, in \S\ref{Sec:3-bounded-cohomology} we return to our original motivation and deduce Theorem~\ref{Thm3:bounded-cohomology-grigorchuk}, and obtain a further result on invariant quasimorphisms on free groups, answering another question of Grigorchuk from 1996 (Corollary~\ref{Cor:Grigorchuk2}). 

\subsection*{Acknowledgements} 

I wish to thank Martin Bridson and Ashot Minasyan for helpful comments and encouragement. Jack Button has informed me that he has previously announced a proof of Neumann's conjecture (the Corollary above). 

This article was prepared with the assistance of GPT 6.2 (Astra), accessed via ChatGPT, which contributed to the development of the arguments in the article, most notably by suggesting the use of odd-plain groups in the proof of Lemma~\ref{Lem:key-lemma}. All text in this article was entirely human-written.

\section{Proof of Theorem~\ref{Thm1:virutal-surject}}\label{Sec:proof-of-theoremvirtualsurject}

\noindent The goal of this section is to prove Theorem~\ref{Thm1:virutal-surject}. We first fix some notation and terminology. Given a group $B$ and an injective endomorphism $\varphi \colon B \hookrightarrow B$, we denote by $B \ast_\varphi$ the ascending HNN extension $B \ast_\varphi = \pres{}{B, t}{t^{-1}bt = \varphi(b) \: (b \in B)}$, where $t$ is the stable letter. For a finitely generated group $G$, we write $d(G)$ for its minimum number of generators, and $b_1(G)$ for its rational first Betti number. A group is \textit{plain} if it can be written as a free product of finitely many cyclic groups. For our purposes, we will find it convenient to introduce the terminology \textit{odd-plain} for plain groups in which all finite free factors have odd order. We note that by Kurosh's theorem, it is immediate that any finitely generated subgroup of an odd-plain group is also odd-plain. Finally, we will say that an element $g \in G$ is \textit{indivisible} if it can not be written as $g = h^k$ for any $h \in G$ and $k \geq 2$.

Our Lemma~\ref{Lem:key-lemma} below will be our key lemma, and its proof makes central use of results by Louder \cite{Louder2013} and Mutanguha \cite{Mutanguha2021}. Specifically, we will use the following consequence of Louder's theorem on adjoining roots \cite[Theorem~1.3]{Louder2013}. Let $U \leq V$ be finitely generated odd-plain groups, and suppose that $V = \langle U, x \rangle$, where $x^n \in U$ is an indivisible element of infinite order in $U$, for some $n \geq 2$. Then either $\langle x^n \rangle$ is a free factor of $U$, or else we will have 
\begin{equation}\label{Eq:scott-decreases}
(b_1(V), d(V)) < (b_1(U), d(U))
\end{equation}
in the lexicographical ordering. Indeed, the \textit{Scott complexity} of an odd-plain group $U$ is simply the ordered pair $(b_1(U)-1, d(U) - b_1(U))$. Louder's theorem shows that this complexity cannot increase under the above hypotheses, and that equality implies that $\langle x^n \rangle$ is a free factor of $U$. With this in mind, we can now state and prove our lemma.

\begin{lemma}\label{Lem:key-lemma}
Let $B$ be a finitely generated odd-plain group, and let $\varphi \colon B \hookrightarrow B$ be an injective endomorphism. Suppose that there exists a homomorphism $\rho \colon B \ast_{\varphi} \to P$ to a finite group $P$ such that $\rho(B)$ is non-abelian and of odd order. Then $B \ast_{\varphi}$ virtually surjects onto a non-elementary hyperbolic group. 
\end{lemma}
\begin{proof}
The proof will be by induction on the lexicographically ordered pair $(b_1(B), d(B))$. The idea of the proof is to find an infinite-order element of $B$ which is mapped to a proper power of itself by an endomorphism $\varphi$, after passing to a finite index subgroup of the HNN extension. This element is then used \textit{either} to change the base group \textit{or} to pass to a quotient; thereby decreasing the induction parameter in both cases while preserving the finite image $\rho(B)$.

First, if $d(B) \leq 1$ then $B$ is cyclic, and the lemma holds vacuously. Thus, suppose $d(B) \geq 2$ and that the lemma holds for all smaller values of the induction parameter. Let $B_0$ be any fully invariant free subgroup of finite index in $B$; such subgroups exist, indeed we may take e.g.\ the kernel of the map from $B \to B^\ab / \ell B^\ab$, where $\ell$ is the least common multiple of the orders of the finite cyclic free factors of $B$. Of course if $B$ is free, then we may take $B_0 = B$, but we note already now that the inductive argument below will in general introduce torsion into the base group. Now $B$ is necessarily non-abelian since $\rho(B)$ is non-abelian, and hence $B_0$ is necessarily non-abelian, since $B$ contains no involutions. Moreover, since $B_0$ is fully invariant, $\varphi$ restricts to an injective endomorphism $\varphi_0 \colon B_0 \to B_0$ with $\varphi_0 = \varphi |_{B_0}$, and $G_0 := B_0 \ast_{\varphi_0}$ is a finite-index subgroup of $B \ast_{\varphi}$. 

If $G_0$ is hyperbolic, then it is non-elementary hyperbolic since $B_0$ is non-abelian free, and we are done. On the other hand, Button \cite[Corollary~4.6]{Button2008} proved that if $H$ is a mapping torus of an endomorphism of a free group, and $\Z^2 \leq H$, then either $H \cong \BS(1,\pm 1)$ or else $H$ is large. Consequently, if $\Z^2 \leq G_0$, then $G_0$ is necessarily large, and we are done. 

Hence, we may assume $G_0$ is not hyperbolic and does not contain $\Z^2$. By a theorem of Mutanguha \cite[Theorem~5.2.7]{Mutanguha2021}, non-hyperbolicity of a mapping torus $F \ast_{\phi}$ of an injective endomorphism $\phi \colon F \hookrightarrow F$ with $F$ a finitely generated free group is equivalent to the existence of integers $d, m \geq 1$, and elements $a \in F$ and $1 \neq v \in F$ such that $\phi^m(v) = a v^{\pm d} a^{-1}$ (in the terminology of \cite{Mutanguha2021}, $[\phi]$ has an \textit{invariant cyclic subgroup system} with index $d$). Thus, since $G_0$ is not hyperbolic, fix some $1 \neq v \in B_0$, $a \in B_0$, and integers $m, d \geq 1$ such that $\varphi^m(v) = av^{\pm d}a^{-1}$. Passing to a further iterate if necessary, we may assume that the exponent of $v^{\pm d}$ is positive. Since $G_0$ contains no copy of $\Z^2$, we necessarily have $d \geq 2$. 

Since every infinite-order element of $B$ has infinite cyclic centralizer, we may write $v = w^k$ for some indivisible (i.e.\ not a proper power) $w \in B$ and $k \geq 1$. As $\varphi_0^m(v) = \varphi^m(v)$, we have $(a^{-1}\varphi^m(w)a)^k = (w^d)^k$. By uniqueness of roots of infinite-order elements in $B$, we thus have $\varphi^m(w) = aw^da^{-1}$. Passing to the index-$m$ subgroup $\langle B, t^m \rangle \leq B \ast_{\varphi}$, and taking $t^m a$ as the new stable letter, we may consequently assume that $\varphi(w) = w^d$. 

Let $V = \langle \varphi(B), w \rangle \leq B$, which is finitely generated and hence also odd-plain. Since $\varphi(B) \leq V$ and $V \leq B$, we have $\varphi(V) \leq V$. Furthermore, the natural inclusion $V \ast_{\varphi|_V} \hookrightarrow B \ast_{\varphi}$ is an isomorphism, since its image contains $t \varphi(B) t^{-1} = B$. Moreover, since $\rho(\varphi(B))$ is both conjugate to and contained in the finite group $\rho(B)$, they must be equal, and so we have $\rho(V) = \rho(\varphi(B)) = \rho(B)$. Thus we have an odd-plain group $V$, with no involutions, which is a quotient of the group obtained from $\varphi(B)$ by adjoining a root of the indivisible element $\varphi(w)$ of infinite order. Consequently, by the consequence of Louder's theorem \cite[Theorem~1.3]{Louder2013} discussed above, we have that either $\langle \varphi(w) \rangle$ is a free factor of $\varphi(B)$, or else \eqref{Eq:scott-decreases} holds. In the latter case, we would be done by induction, since $\rho(V) = \rho(B)$. Thus, assume we are in the former case, i.e.\ that $\langle \varphi(w) \rangle$ is a free factor of $\varphi(B)$. 

Since $\varphi$ is injective, we have $B = \langle w \rangle \ast A$ for some $A \leq B$. Let $N := |\rho(B)| < \infty$, and consider the quotient $B' := B / \llangle w^N \rrangle \cong C_N \ast A$. Since $N$ is odd, $B'$ is also odd-plain. Furthermore, $b_1(B') = b_1(B)-1$. As $\varphi(w) = w^d$, the endomorphism $\varphi$ induces an endomorphism $\varphi \colon B' \to B'$, which we slightly abusively denote by the same letter. The map $\rho$ also descends to $B'$, since $\rho(w^N) = 1$. Consider the sequence of epimorphisms 
\[
B' \twoheadrightarrow \varphi(B') \twoheadrightarrow \varphi^2(B') \twoheadrightarrow \cdots. 
\]
By Kurosh's theorem, each group in this sequence is odd-plain, and the orders of their finite cyclic free factors are uniformly bounded. Moreover, each is generated by at most $d(B')$ elements, so by Grushko's theorem only finitely many isomorphism types occur. Since odd-plain groups are virtually free, and since finitely generated virtually free groups are hopfian, there exists some $j \geq 0$ such that $\varphi$ is injective on $\varphi^j(B')$.  

Since $\rho(\varphi^j(x))$ is conjugate to $\rho(x)$ for all $x \in B'$, we have $\ker(\varphi^j) \leq \ker(\rho)$. Thus, replacing $B'$ by $B' / \ker(\varphi^j) \cong \varphi^j(B')$, we may assume that $\varphi \colon B' \to B'$ is injective, and that $B'$ is odd-plain with $\rho(B') = \rho(B)$ and $b_1(B') \leq b_1(B) - 1$. The quotient $B \twoheadrightarrow B'$ induces an epimorphism $B \ast_{\varphi} \twoheadrightarrow B' \ast_{\varphi}$, through which $\rho$ factors. Since $b_1(B') < b_1(B)$, we have $(b_1(B'), d(B')) < (b_1(B), d(B))$ in the lexicographical ordering, so we are done by induction. 
\end{proof}

We remark that the proof of Lemma~\ref{Lem:key-lemma} is inspired in part by recent arguments of Logan \cite[Lemma~3.4]{Logan2025} and Button \cite[Theorem~5.5]{Button2026}, which use primitivity of elements mapped to proper powers of themselves under injective endomorphisms of free groups. In our setting, by using odd-plain groups rather than free groups, Louder's theorem \cite[Theorem~1.3]{Louder2013} allows us to extend the rank reduction argument by using Scott complexity instead of rank. In the setting of odd-plain groups, once $w$ generates a free factor, we may impose the relation $w^N =1$ and thereby decrease the rational first Betti number, which cranks the handle and allows the induction to terminate.

With this lemma in hand, we are now ready to give the comparatively short proof of our first main result. 

\begin{proof}[Proof of Theorem~\ref{Thm1:virutal-surject}]

By a theorem of Borisov \& Sapir \cite[Theorem~3.1]{Borisov2009}, for every sufficiently large prime $p$, the mapping torus $F \ast_\varphi$ has a finite-index subgroup which is residually a finite $p$-group and is itself a mapping torus of a finite-index subgroup of $F$. Choose some prime $p>2$ for which such a subgroup exists and replace our group by this subgroup, so that we may assume that $F \ast_\varphi$ is residually a finite $p$-group. Since $F$ is non-abelian, there exists a homomorphism $\rho \colon F\ast_{\varphi} \to P$ to a finite $p$-group $P$ such that $\rho(F)$ is non-abelian. Hence we may apply Lemma~\ref{Lem:key-lemma}, so that $F\ast_{\varphi}$ virtually surjects onto a non-elementary hyperbolic group. 
\end{proof}

Using a classical result of Feighn \& Handel \cite{Feighn1999}, we can immediately obtain the following trichotomy also for finitely generated subgroups of mapping tori of free groups.

\begin{corollary}\label{Cor:Subgroups-of-ascendingHNN}
Let $G$ be an ascending HNN extension of a free group, and let $H \leq G$ be a finitely generated subgroup. Then exactly one of the following holds:
\begin{enumerate}
\item $H$ is cyclic.
\item $H$ is isomorphic to $\BS(1,n)$ for some $n \neq 0$.
\item $H$ virtually surjects onto a non-elementary hyperbolic group.
\end{enumerate}
\end{corollary}
\begin{proof}
Assume $H$ is non-trivial. Then by the celebrated theorem of Feighn \& Handel \cite[Theorem~1.2]{Feighn1999}, since $H$ is a non-trivial  finitely generated subgroup of an ascending HNN extension, it too decomposes as an HNN extension $H \cong \pres{}{B, t}{t^{-1}at = \varphi(a) \quad (a \in A)}$ where $B$ is a finitely generated free group, $A \leq B$ is a free factor, and $\varphi \colon A \to B$ is injective. There are two cases to consider. First, assume $A=B$. Then $H$ is an ascending HNN extension of the free group $B$. When $\rk(B) = 0$, we have $H \cong \Z$, which is case (1). When $\rk(B) = 1$, injectivity of $\varphi$ gives $H \cong \pres{}{a,t}{t^{-1}at = a^n} = \BS(1,n)$ for some $n \neq 0$, which is case (2). Finally, when $\rk(B) \geq 2$, our Theorem~\ref{Thm1:virutal-surject} applies, giving (3). 

Finally, assume $A<B$ is a proper subgroup. We extend a basis of $A$ to one of $B$, so that $\rk(B) > \rk(A)$, and note that the deficiency, i.e.\ the number of generators minus the number of relations, of the above presentation for $H$ is then $1 + \rk(B) - \rk(A) \geq 2$. In particular, the deficiency of $H$ must also be at least $2$. By the main theorem of \cite{Baumslag1978}, $H$ virtually surjects $F_2$, so case (3) holds. 
\end{proof}

We note finally that in the last case of Corollary~\ref{Cor:Subgroups-of-ascendingHNN}, we can additionally say that it is SQ-universal.

\section{Proof of Theorem~\ref{Thm2:one-realtor-SQ}}\label{Sec:SQ-universality}

\noindent In this section, we will prove Theorem~\ref{Thm2:one-realtor-SQ}, and with it resolve Neumann's 1969 conjecture. We will begin with a structural result on finitely generated subgroups of one-relator groups. A group $G$ \textit{commensurates} the subgroup $H \leq G$ if $H \cap gHg^{-1}$ has finite index in $H$ for all $g \in G$. Next, $G$ is said to be \textit{acylindrically hyperbolic} if it admits a non-elementary acylindrical action on a hyperbolic space; see \cite{Osin2016} for further details. We will only use established results and implications for acylindrically hyperbolic groups, and so we do not include a full definition here.

Minasyan \& Valiunas \cite[Proposition~6.1]{Minasyan2026} proved that if $G$ is a one-relator group on at least two generators, then either (i) there is an infinite order element $a \in G$ such that $G$ commensurates the cyclic subgroup $\langle a \rangle$; or (ii) $G$ is isomorphic to a strictly ascending HNN extension of a finitely generated non-abelian free group $F$ with respect to some injective endomorphism $\varphi \colon F \to F$; or (iii) $G$ is acylindrically hyperbolic. In this section, we will extend this classification to all finitely generated subgroups of one-relator groups, guided by their proof. We begin with a useful lemma.

\begin{lemma}\label{Lem:minimal-no-fixed-end-gives-3-options}
Let $H$ act minimally and without inversions on a simplicial tree $\cT$, without fixing any point of $\partial \cT$. If some non-trivial finite geodesic path in $\cT$ has cyclic pointwise stabilizer, then $H$ is either virtually cyclic, acylindrically hyperbolic, or commensurates an infinite cyclic subgroup. 
\end{lemma}
\begin{proof}
Suppose that $H$ is neither virtually cyclic nor acylindrically hyperbolic. By \cite[Theorem~2.1]{Minasyan2015}, this implies that for any two vertices $u, v \in \cT$ the pointwise stabilizer $\Stab_H(u) \cap \Stab_H(v)$ is infinite, and in particular every finite geodesic path in $\cT$ has infinite pointwise stabilizer. Let $I$ be a finite geodesic path with cyclic pointwise stabilizer $C$, which exists by assumption. By \cite[Lemma~4.5]{Minasyan2015}, there exists a hyperbolic element $t \in H$ such that the axis $L$ of $t$ contains $I$. Since $I$ and $tI$ lie on the axis of $t$, there is a finite geodesic path containing both, and hence $C \cap tCt^{-1}$ is infinite. Since $C$ and $tCt^{-1}$ are infinite cyclic and have infinite intersection, they are commensurable, i.e.\ $t$ commensurates $C$. 

Now for any $g \in H$, the axes $L$ and $gL$ contain rays lying in a common bi-infinite geodesic. Hence, for suitable integers $i, j \in \Z$, the geodesic paths $t^i I$ and $gt^j I$ lie inside a common finite geodesic path, and hence $t^i C t^{-i} \cap gt^j C t^{-j} g^{-1} \neq 1$. Since  $C$ is commensurable with $tCt^{-1}$ by the above argument, and commensurability is a transitive property, it follows that $C$ and $gCg^{-1}$ are commensurable. Hence $H$ commensurates the infinite cyclic subgroup $C$, as was to be shown. 
\end{proof}

This now lets us prove the following coarse classification for finitely generated subgroups of one-relator groups, extending \cite[Proposition~6.1]{Minasyan2026}.

\begin{proposition}\label{Prop:non-amenable-subgroups-of-OR}
Let $H$ be a finitely generated subgroup of a one-relator group. Then at least one of the following holds:
\begin{enumerate}
\item $H$ is acylindrically hyperbolic;
\item $H$ is virtually cyclic;
\item $H$ is a generalized Baumslag--Solitar group;
\item $H$ is a strictly ascending HNN extension of a non-abelian finitely generated free group.
\end{enumerate}
\end{proposition}
\begin{proof}
Let $G$ be a finitely generated one-relator group, let $H \leq G$ be a finitely generated subgroup, and suppose that neither (1) nor (2) holds. By the B.\ B.\ Newman Spelling Theorem \cite{Newman1968}, if $G$ has torsion, then $G$ is hyperbolic, and hence by \cite[Lemma~15.4(2)]{Bogopolski2022} its finitely generated subgroup $H$ is either acylindrically hyperbolic or virtually cyclic, which is a contradiction. Hence $G$ is torsion-free. By Lyndon's Identity Theorem \cite{Lyndon1950}, the cohomological dimension $\cd_\Z(G)$ of $G$ is at most $2$, and hence also $\cd_\Z(H) \leq 2$. If $\cd_\Z(H) \neq 2$, then $H$ is free by the Stallings--Swan theorem \cite{Stallings1968, Swan1969}. Since $H$ is not virtually cyclic, it must then be non-abelian free, and hence acylindrically hyperbolic, a contradiction to our assumption. Hence $\cd_\Z(H) = 2$. 

Consider now the Magnus--Moldavanskii--Masters hierarchy \cite[Theorem~2.2.2]{ORG} for $G$, which gives a sequence
\[
G = G_0 \geq G_1 \geq \cdots \geq G_n
\]
for some $n \geq 1$, with $G_n$ free and where each $G_{i}$ is obtained as an HNN extension of $G_{i+1}$ with free associated subgroups (Magnus subgroups), and all $G_0, \dots, G_n$ are one-relator groups. If $H$ fixes a vertex in the Bass--Serre tree associated to the splitting of $G_0$, then $H$ is conjugate into the one-relator group $G_1$. Repeating this argument, and since $H$ is not free, we find that $H$ acts without a global fixed point on the Bass--Serre tree $\cT$ associated to some splitting in the hierarchy. Replacing $\cT$ by its minimal $H$-invariant subtree, we distinguish two cases, according to whether or not $H$ fixes a point of $\partial\cT$. 

\textbf{Case 1.} \textit{$H$ fixes no point of $\partial \cT$.} Fix the orientation on every edge of $\cT$ induced by the ambient HNN extension. Then there exist two distinct edges $e_1, e_2$ with a common initial or terminal vertex $v$, since otherwise $\cT$ would be a coherently oriented bi-infinite geodesic by minimality, and $H$ would fix both points of $\partial\cT$, a contradiction. Writing $K$ for the ambient HNN extension, there exists an element $g \in \Stab_K(v) \setminus \Stab_K(e_1)$ such that $ge_1 = e_2$, and hence $\Stab_K(e_2) = g \Stab_K(e_1)g^{-1}$. Now $\Stab_K(e_1)$ is a Magnus subgroup of the one-relator group $\Stab_K(v)$. But a theorem of Bagherzadeh \cite[Theorem~B]{Bagherzadeh1976} states that the intersection of any Magnus subgroup $M$ with any of its conjugates $gMg^{-1}$ is cyclic, for $g \not\in M$ (cf.\ the geometric formulation in \cite[Proposition~2.5]{Minasyan2026}). Hence $\Stab_K(e_1) \cap \Stab_K(e_2)$ is cyclic. In particular, the common stabilizer of $e_1$ and $e_2$ in $H$ is cyclic. Thus there is a geodesic path of length two in $\cT$ that has cyclic pointwise stabilizer. Hence, by Lemma~\ref{Lem:minimal-no-fixed-end-gives-3-options}, we conclude that $H$ commensurates an infinite cyclic subgroup. Now a classical theorem of Kropholler \cite[Theorem~C]{Kropholler1990} states that any finitely generated group of cohomological dimension $2$ which commensurates an infinite cyclic subgroup is necessarily a generalized Baumslag--Solitar group. Thus, $H$ is a generalized Baumslag--Solitar group, i.e.\ (3) holds. 

\textbf{Case 2.} \textit{$H$ fixes a point of $\partial \cT$.} By a result of Minasyan--Osin \cite[Lemma~4.9]{Minasyan2015}, the elliptic elements of $H$ form a normal subgroup $N \trianglelefteq H$ with cyclic quotient $H / N$. Since $H$ is finitely generated and has no global fixed vertex, this quotient is infinite. Choose $t \in H$ projecting onto a generator in the quotient $H/N$ and translating towards the fixed point of $\partial \cT$. Let $B$ be the stabilizer in $H$ of an edge lying on the axis of $t$. Every element of $N$ fixes pointwise a half-ray of this axis, and hence 
\[
t^{-1}Bt \leq B \quad \text{and} \quad N = \bigcup_{i \geq 0} t^i B t^{-i}.
\]
Since $H = N \rtimes \langle t \rangle$, it follows by normal forms that $H$ is an ascending HNN extension of $B$. But $B$ is free, as a subgroup of a Magnus subgroup, and so we conclude that $H$ is an ascending HNN extension of a free group. 

Thus, by a theorem of Feighn--Handel \cite[Theorem~1.2]{Feighn1999}, $H$ splits as an HNN extension with a finite rank free base $F$ and one associated subgroup $A$ a free factor of $F$. If $A \neq F$, then $A$ is malnormal in $F$ and hence weakly malnormal in $H$, and both associated subgroups are proper since they have equal rank. But then Minasyan \& Osin \cite[Corollary~2.3]{Minasyan2015} gives that $H$ is acylindrically hyperbolic, which is a contradiction. Hence $A=F$, and so $H$ is an ascending HNN extension of $F$ with respect to an injective endomorphism $\varphi \colon F \to F$.

Finally, since $H$ is not cyclic, $F$ is non-trivial. If $F$ is infinite cyclic, then $H \cong \Z \ast_\varphi$ is a solvable Baumslag--Solitar group, so (3) holds. Hence, assume that $F$ is non-abelian. If $\varphi$ is not surjective, then (4) holds. Hence, assume $\varphi$ is surjective, i.e.\ $\varphi \in \Aut(F)$. By a theorem of Genevois \& Horbez \cite[Corollary~1.5]{Genevois2021}, the group $F \rtimes_\varphi \Z$ is acylindrically hyperbolic if and only if the image of $\varphi$ in $\Out(F)$ has infinite order. Since $H$ is not acylindrically hyperbolic by assumption, the image of $\varphi$ has finite order in $\Out(F)$, and hence $H$ has a finite index normal subgroup isomorphic to $F \times \Z$. The center of $F \times \Z$ is infinite cyclic and characteristic, and therefore normal in $H$. Hence $H$ commensurates the infinite cyclic center of this copy of $F \times \Z$. Since $\cd_\Z(H) = 2$, we conclude by Kropholler \cite[Theorem~C]{Kropholler1990} that $H$ is a generalized Baumslag--Solitar group, i.e.\ we are in case (3). This completes the proof of the result.
\end{proof}

This classification result now lets us prove Theorem~\ref{Thm2:one-realtor-SQ}.

\begin{proof}[Proof of Theorem~\ref{Thm2:one-realtor-SQ}]
Let $H$ be a finitely generated subgroup of a one-relator group. First, note that the two possibilities in the statement of the theorem are mutually exclusive, since every group in (i) is amenable and hence never SQ-universal. Suppose that (i) does not hold. By Proposition~\ref{Prop:non-amenable-subgroups-of-OR}, it suffices to consider the four cases therein. 

In case (1), i.e.\ if $H$ is acylindrically hyperbolic, then $H$ is SQ-universal by a theorem of Dahmani--Guirardel--Osin \cite[Theorem~8.1(a)]{Dahmani2017} (cf.\ \cite[Theorem~1.2]{Osin2016}). In case (2), i.e.\ if $H$ is virtually cyclic, then $H$ satisfies a non-trivial law, and hence by a theorem of Karrass \& Solitar \cite[Theorem~5]{Karrass1971} (cf.\ also \cite{Newman1973}) it is either cyclic, infinite dihedral, or isomorphic to $\BS(1,n)$ for some $n \neq 0$, contradicting that (i) does not hold. In case (3), i.e.\ if $H$ is a generalized Baumslag--Solitar group, then since (i) does not hold, $H$ is SQ-universal by a theorem of Button \& Kropholler \cite[Theorem~3.2]{Button2016}. Finally, in case (4), i.e.\ if $H$ is a strictly ascending HNN extension of a non-abelian finitely generated free group, then Theorem~\ref{Thm1:virutal-surject} implies that $H$ has a finite index subgroup which surjects onto a non-elementary hyperbolic group. Ol'shanskii \cite[Theorem~1]{Olshanskii1995} and Delzant \cite[Theorem~3.5]{Delzant1996} proved that every non-elementary hyperbolic group is SQ-universal. Consequently, $H$ is virtually SQ-universal; but Neumann \cite[p.~1]{Neumann1973} proved that every virtually SQ-universal group is SQ-universal, so $H$ is SQ-universal. 
\end{proof}

In particular, we obtain an affirmative answer to Neumann's 1969 conjecture \cite[p. 5]{Neumann1973}: every non-solvable one-relator group is SQ-universal. Indeed, it is well-known that a one-relator group is solvable if and only if it is cyclic, infinite dihedral, or isomorphic to $\BS(1,n)$, which thus immediately gives SQ-universality in the non-solvable case by Theorem~\ref{Thm2:one-realtor-SQ}.

\section{Proof of Theorem~\ref{Thm3:bounded-cohomology-grigorchuk}}\label{Sec:3-bounded-cohomology}

\noindent In this section, we will use our Theorem~\ref{Thm1:virutal-surject} to obtain some results on the bounded cohomology of subgroups of one-relator groups. We will not require much technical machinery from the theory of bounded cohomology, but recall some of the central definitions. 

For a group $G$, the \textit{bounded cohomology} $\HH^\bullet_b(G, \R)$ is the cohomology of the subcomplex of the usual group cochain complex consisting of the \textit{bounded} cochains, i.e.\ those cochains having finite $\ell^\infty$-norm. The inclusion of bounded cochains into all cochains induces the comparison map $\HH_b^\bullet(G, \R) \rightarrow \HH^\bullet(G, \R)$, whose kernel is denoted $\EH_b^\bullet(G, \R)$ and called the \textit{exact bounded cohomology} of $G$. For further background on bounded cohomology, we refer the reader to the monograph by Frigerio \cite{Frigerio2017}. A function $\phi \colon G \to \R$ is called a \textit{quasimorphism} if there exists a constant $D \geq 0$ such that $|\phi(gh) - \phi(g) - \phi(h)| \leq D$ for all $g, h \in G$. The smallest such $D$ is called the \textit{defect} of $\phi$. A quasimorphism $\phi$ is called \textit{homogeneous} if $\phi(g^n) = n\phi(g)$ for all $g \in G$ and $n \in \Z$. The vector space of homogeneous quasimorphisms on $G$ is denoted $\cQ_h(G)$. Taking coboundaries of homogeneous quasimorphisms yields the classical identification 
\begin{equation}\label{Eq:EH-identification}
\EH_b^2(G, \R) \cong \cQ_h(G) / \Hom(G, \R)
\end{equation}
see e.g.\ \cite[Proposition~3.3.1]{Bavard1991}. In particular, every surjective homomorphism $G \twoheadrightarrow Q$ induces an injection $\EH_b^2(Q, \R) \hookrightarrow \EH_b^2(G, \R)$. Indeed, the pullback of a homogeneous quasimorphism along a surjection is a homomorphism if and only if the original quasimorphism is a homomorphism. We refer the reader to the monograph by Calegari \cite{Calegari2009} for further background and connections between bounded cohomology and quasimorphisms. 

Now, the following lemma is essentially an application of a theorem due to Bestvina \& Fujiwara \cite[Theorem~8]{Bestvina2002}, and we record it for completeness. 

\begin{lemma}\label{Lem:coset-argument}
If $G$ virtually surjects a non-elementary hyperbolic group, then $\dim\EH_b^2(G, \R) = \infty$.
\end{lemma}
\begin{proof}
By passing to the normal core if necessary, we may assume without loss of generality that $G$ has a finite index \textit{normal} subgroup $N$ surjecting onto a non-elementary hyperbolic group $Q$. Write $K$ for the kernel of this surjection, and $d = [G : N]$. The action of $G$ by left multiplication on $G / K$ commutes with the free right action of $Q = N / K$, which has $d$ orbits. We thus obtain a homomorphism $\rho \colon G \to Q^d \rtimes S_d$. Moreover, $\rho(N) \leq Q^d$ projects surjectively onto the coordinate corresponding to the single coset $N$, and $\rho(N) = \rho(G) \cap Q^d$. Let $X$ be the Cayley graph of $Q$ with respect to a finite generating set. Since $Q$ is non-elementary hyperbolic, its action on $X$ satisfies WPD in the sense of Bestvina \& Fujiwara \cite{Bestvina2002}. Moreover, since the projection of $\rho(N)$ onto the coordinate corresponding to the coset $N$ is surjective, the corresponding action on $X$ is non-elementary. Thus, by Bestvina \& Fujiwara \cite[Theorem~8]{Bestvina2002} we have $\dim \EH_b^2(\rho(G), \R) = \infty$. Since surjective homomorphisms induce injections in $\EH^2_b$, the conclusion follows.
\end{proof}

We can now directly prove the third main theorem from the introduction. 

\begin{proof}[Proof of Theorem~\ref{Thm3:bounded-cohomology-grigorchuk}]
Let $H$ be a non-amenable finitely generated subgroup of a one-relator group. Since every virtually cyclic group is amenable, by Proposition~\ref{Prop:non-amenable-subgroups-of-OR} there are three cases to consider for $H$, as in the statement of that proposition.

If we are in case (1), i.e.\ if $H$ is acylindrically hyperbolic, then \cite[Theorem~7]{Bestvina2002} immediately gives that $\dim \EH^2_b(H, \R) = \infty$. 

In case (3), i.e.\ if $H$ is a generalized Baumslag--Solitar group, then write $H$ as the fundamental group of a finite reduced graph of infinite cyclic groups. If the underlying graph is a tree, then the intersection $C$ of all its vertex groups is an infinite cyclic central subgroup of $H$. Moreover, the quotient $H / C$ is the fundamental group of a finite graph of finite groups, and consequently is virtually free. Since $H$ is non-amenable, $H/C$ is not virtually cyclic. Hence $H/C$ is non-elementary hyperbolic, so that by Lemma~\ref{Lem:coset-argument} we have that $\dim \EH_b^2(H, \R) = \infty$. Otherwise, if the underlying graph is not a tree, then by removing an edge lying on a cycle in the underlying graph, we may express $H$ as an HNN extension with infinite cyclic associated subgroups. Both associated subgroups are proper subgroups of the base group, as otherwise the base group would be cyclic, and hence $H$ would be a solvable Baumslag--Solitar group and hence amenable, a contradiction. Thus $H$ is an HNN extension of a group with infinite cyclic associated subgroups, both proper; and hence a theorem of Grigorchuk \cite[Theorem~5 and Remark 3]{Grigorchuk1996} gives that $\dim \EH^2_b(H, \R) = \infty$. 

Finally, in case (4), i.e.\ if $H$ is a strictly ascending HNN extension of a non-abelian finitely generated free group, then by Theorem~\ref{Thm1:virutal-surject} it virtually surjects onto a non-elementary hyperbolic group, and hence $\dim\EH_b^2(H, \R) = \infty$ follows from Lemma~\ref{Lem:coset-argument}. This completes the proof. 
\end{proof}

In particular, this gives an affirmative answer to a 1996 question of Grigorchuk \cite[Question~1]{Grigorchuk1996}: does every non-amenable one-relator group have $\HH^2_b(G) \neq 0$? Since we obviously have $\dim \HH^2_b(G) \geq \dim \EH^2_b(G)$, our Theorem~\ref{Thm3:bounded-cohomology-grigorchuk} thus answers this question affirmatively, and extends it to all finitely generated subgroups of one-relator groups. 

\begin{corollary}\label{Cor:Grigorchuk1}
Let $H$ be a finitely generated subgroup of a one-relator group. Then $H$ is amenable if and only if $\HH_b^2(H, \R) = 0$. 
\end{corollary}

We can also use our Theorem~\ref{Thm1:virutal-surject} to answer a second question of Grigorchuk from the same article, where he asks for the existence of $\varphi$-invariant quasimorphisms in the case of ascending HNN extensions of finitely generated free groups \cite[Question~2]{Grigorchuk1996}. We give a positive answer to this question, in the following precise sense. 

\begin{corollary}\label{Cor:Grigorchuk2}
Let $F$ be a non-abelian finitely generated free group, and let $\varphi \colon F \hookrightarrow F$ be an injective endomorphism. Then the vector space of $\varphi$-invariant homogeneous quasimorphisms on $F$, modulo $\varphi$-invariant homomorphisms, is infinite-dimensional.
\end{corollary}
\begin{proof}
Let $G = F \ast_\varphi$. By Theorem~\ref{Thm1:virutal-surject}, the group $G$ virtually surjects onto a non-elementary hyperbolic group, so by Lemma~\ref{Lem:coset-argument} we have $\dim \EH^2_b(G, \R) = \infty$. Since homogeneous quasimorphisms are invariant under conjugacy, restriction induces a linear map 
\[
\frac{\cQ_h(G)}{\Hom(G, \R)} \longrightarrow \frac{\cQ_h(F)^\varphi}{\Hom(F, \R)^\varphi}
\]
where the $\varphi$-exponent indicates taking invariants. We claim that this map is injective. Indeed, suppose that $\phi \colon G \to \R$ is a homogeneous quasimorphism on $G$ whose restriction to $F$ is a homomorphism, i.e.\ an element which vanishes in the above map. Since this restriction is $\varphi$-invariant, it extends to a homomorphism on $G$ taking the value $\phi(t)$ on the stable letter $t$. Subtracting this homomorphism from $\phi$, we may assume that $\phi$ vanishes on $F$ and on $\langle t \rangle$. 

But now by conjugacy invariance, $\phi$ vanishes on the kernel $N = \bigcup_{i \geq 0} t^i F t^{-i}$ of the natural surjection $G \twoheadrightarrow \Z$. Since $G = N \rtimes \langle t \rangle$, it follows that $\phi$ is bounded by its defect on $G$. But $\phi$ is homogeneous, so $\phi = 0$. This proves injectivity, and hence also the corollary. 
\end{proof}

This answers \cite[Question~2]{Grigorchuk1996} affirmatively. We remark that the condition that $F$ be finitely generated cannot be dropped from Corollary~\ref{Cor:Grigorchuk2}. Indeed, Dekimpe \& Gon\c{c}alves \cite[Proposition~5.1]{Dekimpe2014} constructed an automorphism $\varphi$ of the free group of countably infinite rank such that every element is of the form $x \varphi(x)^{-1}$. In particular, every $\varphi$-invariant homogeneous quasimorphism is therefore bounded by its defect, and so it vanishes identically; in other words, Grigorchuk's second question has a negative answer in this case. 

\clearpage

\bibliographystyle{amsalpha}
\bibliography{neumann-cfnb.bib}

\

\end{document}